\documentclass[11pt,reqno]{amsart}
\usepackage[T1]{fontenc}
\usepackage[utf8]{inputenc}
\usepackage{lmodern}
\usepackage[letterpaper,margin=1.05in,headsep=0.22in,footskip=0.3in]{geometry}
\usepackage{microtype}
\usepackage{mathtools,amssymb,amsthm,stmaryrd,mathrsfs}
\usepackage{booktabs,tabularx}
\usepackage{xcolor}
\usepackage[backend=biber,style=alphabetic,giveninits=true,maxbibnames=99,
  doi=true,isbn=false,url=false,eprint=true]{biblatex}
\usepackage[hidelinks,unicode,pdfauthor={Bilal Aytekin},
  pdftitle={Higher-genus motivic height zeta functions for weighted projective stacks},
  pdfkeywords={weighted projective stacks; motivic zeta functions; function fields}]{hyperref}
\usepackage{bookmark}

\numberwithin{equation}{section}
\allowdisplaybreaks[2]
\DeclareMathOperator{\Jac}{Jac}
\DeclareMathOperator{\Pic}{Pic}

\DeclareMathOperator{\Spec}{Spec}
\DeclareMathOperator{\Sym}{Sym}

\DeclareMathOperator{\ch}{char}
\DeclareMathOperator{\Aut}{Aut}
\DeclareMathOperator{\Frob}{Frob}

\DeclareMathOperator{\Hom}{Hom}

\DeclareMathOperator*{\lcm}{lcm}
\DeclareMathOperator{\ord}{ord}
\DeclareMathOperator{\vdim}{vdim}

\newcommand{\B}{\mathrm B}

\renewcommand{\AA}{\mathbb A}
\newcommand{\AAA}{\mathcal A}
\newcommand{\CC}{\mathbb C}

\newcommand{\EE}{\mathcal E}
\newcommand{\FF}{\mathbb F}
\newcommand{\GG}{\mathbb G}
\newcommand{\GGG}{\mathscr G}
\newcommand{\HHH}{\mathcal H}
\newcommand{\III}{\mathcal I}
\newcommand{\LL}{\mathbb L}

\newcommand{\MMM}{\mathcal M}

\newcommand{\OO}{\mathcal O}
\newcommand{\PPP}{\mathcal P}
\newcommand{\PP}{\mathbb P}
\newcommand{\QQ}{\mathbb Q}

\newcommand{\TT}{\mathcal T}
\newcommand{\VV}{\mathcal V}
\newcommand{\XX}{\mathcal X}

\newcommand{\WW}{\mathcal W}
\newcommand{\WWW}[1][n]{\mathcal W^{\mathrm{min}}_{#1}}
\newcommand{\red}{\mathrm{red}}
\newcommand{\id}{\mathrm{id}}
\newcommand{\wt}{\mathrm{wt}}
\newcommand{\et}{\mathrm{\acute et}}
\newcommand{\Stck}{\mathrm{Stck}}
\newcommand{\Var}{\mathrm{Var}}
\newcommand{\mot}[1][C]{Z_{#1}^{\mathrm{mot}}}
\newcommand{\hw}[1][C]{Z_{#1}^{\mathrm{HW}}}
\newcommand{\kapnum}{P_C^{\mathrm{mot}}}
\newcommand{\groth}{K_0(\Var_k)}
\newcommand{\grotuh}{K_0^{\mathrm{uh}}(\Var_k)}
\newcommand{\Groth}{K_0(\Stck_k)}
\newcommand{\Grotuh}{K_0^{\mathrm{uh}}(\Stck_k)}
\newcommand{\hatgrotuh}{\widehat{\MMM}_k}
\newcommand{\lead}[1]{\mathfrak a_{#1}}

\newtheorem{thm}{Theorem}[section]
\newtheorem{prop}[thm]{Proposition}
\newtheorem{lem}[thm]{Lemma}
\newtheorem{cor}[thm]{Corollary}

\theoremstyle{definition}

\newtheorem{ex}[thm]{Example}
\theoremstyle{remark}
\newtheorem{rmk}[thm]{Remark}

\title[Motivic height zeta functions]{Higher-genus motivic height zeta functions\protect\\
for weighted projective stacks}
\author{Bilal Aytekin}
\date{}

\begin{document}
\begin{abstract}
We obtain an explicit rational expression for the motivic height zeta function of a weighted projective stack over the function field of a smooth projective curve with a rational point. For sufficiently large weights, the numerator can be expressed in terms of the Jacobian and its torsion subgroup schemes.
Over finite fields, we get exact
counts of rational points of fixed height where the leading and secondary terms are determined by the weights, while the tertiary terms depend on the cohomology of the curve. We prove motivic stabilization for the height moduli,
with limiting density equal to a reciprocal zeta value.
\end{abstract}
\maketitle

\section{Introduction}
Counting rational points of bounded height relates the arithmetic of a variety
to its geometry. For a moduli problem, the objects being counted can have
automorphisms, and a stack is often the appropriate parameter space.

We let $C$ be a smooth projective geometrically
connected curve over a field $k$ and consider weighted projective stacks
\[
 \PPP(\vec\lambda)=[(\AA^{N+1}_k\setminus\{0\})/\GG_m],\qquad
 u\cdot(x_i)=(u^{\lambda_i}x_i),
\]
over the function field $K=k(C)$ of $C$. These include ordinary projective spaces and, for a single
weight $d$, the classifying stack $\B\mu_d$.
We try to understand the algebraic stack which
parametrizes $K$-points of $\PPP(\vec\lambda)$ of a fixed height, and what its Grothendieck class
says about point counts over finite fields.

\subsection{Previous work}
Bejleri--Park--Satriano \cite{bps} construct height moduli for rational points of cyclotomic stacks for a
smooth projective curve $C$ of genus $g$. For weighted projective stacks, these are moduli
of minimal weighted linear series on $C$. They carry out the explicit motivic calculation of these spaces for $C=\PP^1$
\cite[Theorem 1.4]{bps}, and predict that the resulting
motivic stabilization extends to arbitrary genus.
Independently, Phillips \cite{phillips} obtains rational height zeta
functions and exact arithmetic formulas over arbitrary global function
fields. For ordinary projective space, the underlying arithmetic results
go back to DiPippo and Wan \cite{dipippo,wan}.

We compute the motivic height zeta function for a curve of arbitrary genus
with a rational point from which the point counts of $\PPP(\vec\lambda)$ follow. This extends the motivic calculation of
Bejleri--Park--Satriano and gives a motivic refinement of Phillips's
arithmetic formulas.

We further give an explicit description of the low-degree contribution to the zeta function
for large weights, and prove a stabilization result for the height moduli.

\subsection{Main results}
Throughout the paper, $k$ is perfect, $C/k$ is smooth, projective, and
geometrically connected of genus $g$, and $x_0\in C(k)$ is fixed. The
weights $\lambda_0,\ldots,\lambda_N$ are positive integers. We write
\[
 \lvert\vec\lambda\rvert=\sum_i\lambda_i,\qquad
 \kappa=\lcm_i\lambda_i,\qquad \delta=\gcd_i\lambda_i.
\]
We assume $\lvert\vec\lambda\rvert>1$ and $\ch k\nmid\kappa$.
Let $K_0(\Var_k)$ be the Grothendieck ring of varieties and $K_0^{\mathrm{uh}}(\Var_k)$ be its quotient where universal homeomorphisms are identified. Set
\[
 \Grotuh=K_0^{\mathrm{uh}}(\Var_k)
      [\LL^{-1},(\LL^j-1)^{-1}\colon j\geq1].
\]
When $\ch k = 0$, we have $\groth = \grotuh$ and $\Groth = \Grotuh$; see
Section \ref{section: grotuh}. We use $[X]$ for the class of a variety in $\groth$ as well as $\grotuh$, and the class of a stack $\XX$ is denoted $\{\XX\}$ in $\Groth$ and $\Grotuh$.

Let $\WW_n=\WW_{n,C}(\vec\lambda)$ parametrize degree-$n$ line bundles
$L$ and sections $s_i\in H^0(C,L^{\lambda_i})$ that are not all zero. We call such a tuple $(L, s_i)$ a $\vec\lambda$-weighted linear series.
Its open substack $\WWW[n]$ consists of minimal series: at each geometric
point $x$ of $C$, some $s_i$ has vanishing order less than $\lambda_i$.
Their $k$-points correspond to $K$-points of $\PPP(\vec\lambda)$ of logarithmic height $n$.
The excluded case $\vec\lambda=(1)$ is trivial: minimality makes the
single section nowhere vanishing, so $\WWW[0]\simeq\Spec k$ and
$\WWW[n]=\varnothing$ for $n>0$.
Define
\[
 Z_{\vec\lambda,C}(t)=\sum_{n\geq0}\{\WWW[n]\}t^n,
 \qquad
 \mot(t)=\sum_{e\geq0}[\Sym^e C]t^e
       =\frac{\kapnum(t)}{(1-t)(1-\LL t)}.
\]
Set
\[
 \lambda_{\min}=\min_i\lambda_i,\qquad
 c_0=\max\left\{0,\left\lceil\frac{2g-1}{\lambda_{\min}}\right\rceil\right\},
 \qquad r_n=n\lvert\vec\lambda\rvert+(N+1)(1-g).
\]

\begin{thm}[Theorem \ref{thm:fac-of-mot-ht-zeta}]\label{theorem:intro-rationality}
There is a polynomial $Q_{\vec\lambda,C}(t)\in\Grotuh[t]$ of degree at
most $c_0+1$ such that
\begin{equation*}
 Z_{\vec\lambda,C}(t)=
 \frac{Q_{\vec\lambda,C}(t)(1-\LL t)}
      {\kapnum(t)(1-\LL^{\lvert\vec\lambda\rvert} t)}.
\end{equation*}
Explicitly,
\begin{align*}
 Q_{\vec\lambda,C}(t)
 ={}&(1-t)(1-\LL^{\lvert\vec\lambda\rvert} t)\sum_{n=0}^{c_0-1}\{\WW_n\}t^n\\
 &+\frac{[\Jac C]t^{c_0}}{\LL-1}
       \bigl[\LL^{r_{c_0}}(1-t)-(1-\LL^{\lvert\vec\lambda\rvert} t)\bigr].
\end{align*}
\end{thm}
Thus only finitely many ambient classes remain to be determined.
When $g\geq1$ and $\lambda_{\min}\geq2g-1$, there is just $\{\WW_0\}$, and
Proposition \ref{proposition:degree-zero} gives
\[
 \{\WW_0\}
 =\sum_{\varnothing\ne S\subseteq\{0,\ldots,N\}}
   [(\Jac C)[\gcd\nolimits_{i \in S}(\lambda_i)]](\LL-1)^{|S|-1}.
\]
Substitution gives an explicit quadratic numerator; see Corollary \ref{corollary: high weight}.

Theorem \ref{theorem:intro-rationality} determines the weighted counts of isomorphism classes of $\vec\lambda$-weighted linear series. If we want access to the unweighted counts of isomorphism classes, we need to understand the inertia stack $\III\WWW[n]$ of $\WWW[n]$. For a closed point $\gamma$ of the finite \'etale scheme $\mu_\kappa$,
let $k_\gamma$ be its residue field and let $r_\gamma$ be the order of
the image of the coordinate in $k_\gamma^\times$. Define
\[
 I_\gamma=\{i\colon r_\gamma\mid\lambda_i\},\qquad
 \vec\lambda_\gamma=(\lambda_i)_{i\in I_\gamma}.
\]
Then the inertia of the height moduli splits into inertia sectors as follows:

\begin{thm}[Lemma \ref{lemma: decomposition of inertia}, Theorem \ref{thm:fac-of-inertia}]\label{theorem:intro-factorization of inertia}
There is an isomorphism of $k$-stacks
\[
 \III\WWW[n](\vec\lambda)
 \simeq\coprod_{\substack{\gamma\in|\mu_\kappa|\\I_\gamma\ne\varnothing}}
   \WWW[n,C_{k_\gamma}](\vec\lambda_\gamma),
\]
where the stacks on the right are viewed over $k$ by composition with $\Spec k_\gamma \to \Spec k$. In particular, if $\mu_\kappa$ splits over $k$,
\[
 \III Z_{\vec\lambda,C}(t)
 =\sum_{\substack{r\mid\kappa\\I_r\ne\varnothing}}
      \varphi(r) Z_{\vec\lambda^{(r)},C}(t),\qquad
 I_r=\{i\colon r\mid\lambda_i\},\qquad
 \vec\lambda^{(r)} = (\lambda_i)_{i \in I_r}.
\]
\end{thm}

Now take $k=\FF_q$. Write
\[
 D_q=\{r\mid\gcd(\kappa,q-1)\colon I_r\ne\varnothing\},\quad
 \lvert\vec\lambda^{(r)}\rvert=\sum_{i\in I_r}\lambda_i,
\]
and let $N_n$ be the number of isomorphism classes of $K$-points of
height $n$. Let $Z_C^{\mathrm{HW}}(t)$ be the Hasse--Weil zeta function of $C$. We write $\zeta_C(s) = Z_C^{\mathrm{HW}}(q^{-s})$. Put $h=|(\Jac C)(\FF_q)|$ and
\[
 P_C(t)=\#_q\kapnum(t)=\prod_\alpha(1-\alpha t)^{m_\alpha}.
\]
The product ranges over the distinct reciprocal roots, all of which have
absolute value $q^{1/2}$.

\begin{thm}[Theorem \ref{theorem: unweighted count}]\label{theorem:intro-unweighted count}
There are explicit polynomials $R_\alpha$ of degree at most $m_\alpha - 1$ such that for every $n\geq0$,
\begin{equation*}
 N_n=\sum_{r\in D_q}\varphi(r)
       \frac{h q^{|I_r|(1-g)}}{(q-1)\zeta_C(\lvert\vec\lambda^{(r)}\rvert)}q^{\lvert\vec\lambda^{(r)}\rvert n}
       +\sum_\alpha R_\alpha(n)\alpha^n+\epsilon_n,
\end{equation*}
where $\varphi(n)$ denotes Euler's totient function. The correction $\epsilon_n$ vanishes for $n\geq2$,
and already for $n\geq1$ if $g>0$.
\end{thm}
Notice that the leading term is
\[
 \gcd(\delta,q-1)
 \frac{h q^{(N+1)(1-g)}}{(q-1)\zeta_C(\lvert\vec\lambda\rvert)}q^{\lvert\vec\lambda\rvert n}.
\]
The secondary exponential terms arise from the proper inertia sectors of the target, whereas the Frobenius terms come from the first cohomology of the source curve. For ordinary projective space the former disappear, and for $C = \PP^1$ the latter disappear.

Bounded-height formulas follow by summing Theorem \ref{theorem:intro-unweighted count}.
Section \ref{section:bounded-height} gives the precise formulas.

\subsection{Relation with motivic stabilization}
\begin{thm}[Theorem \ref{theorem: motivic stabilizationf W_n^min}]\label{theorem:intro-motivic stabilization}
In the dimensional completion of
$K_0^{\mathrm{uh}}(\Var_k)[\LL^{-1}]$,
\begin{equation*}
 \lim_{n\to\infty}\LL^{-\lvert\vec\lambda\rvert n}\{\WWW[n]\}
 =\frac{[\Jac C]\LL^{(N+1)(1-g)}}{\LL-1}
   \mot(\LL^{-\lvert\vec\lambda\rvert})^{-1}.
\end{equation*}
\end{thm}
The limiting factor $\mot(\LL^{-\lvert\vec\lambda\rvert})^{-1}$ can be interpreted as the motivic density of minimality.
This fits the zeta-value stabilization phenomena studied by
Vakil--Wood \cite{vakil-wood} and the motivic probability formalism of
Bilu--Howe \cite{bilu-howe}. Poonen's finite-field Bertini theorem
\cite{poonen-motivic-stabilization} provides a similar arithmetic
appearance of reciprocal zeta values. See also \cite{bernert-faisant-glas}, \cite{bilu-browning}.

\subsection{Proof strategy}
A geometric weighted linear series has a unique \textit{maximal removable divisor}
\[
 E_{\max}=\sum_x\min_i
    \left\lfloor\frac{\ord_x(s_i)}{\lambda_i}\right\rfloor[x].
\]
We construct a finite incidence morphism recording all removable
divisors. After stratifying the moduli of weighted linear series by the \textit{defect number} $\deg E_{\max}$, this morphism becomes a universal
homeomorphism on each stratum with reduced induced structure. This gives, in $\Grotuh$,
\[
 \{\WW_n\}=\sum_{e=0}^n\{\WWW[n-e]\}[\Sym^e C],
 \qquad \sum_{n = 0}^\infty \{\WW_n\} t^n =Z_{\vec\lambda,C}(t)\mot(t).
\]
For $n\geq c_0$, Riemann--Roch describes $\WW_n$ as a weighted
projective bundle over $\Pic^n C$.
Summing its classes gives Theorem \ref{theorem:intro-rationality}.
The inertia decomposition and partial fractions give Theorems \ref{theorem:intro-factorization of inertia} and \ref{theorem:intro-unweighted count}.
A uniform estimate in the dimensional filtration justifies the limit in
Theorem \ref{theorem:intro-motivic stabilization}.

\subsection{Outline}
Section \ref{section: grothendieck rings and zeta functions} fixes the
coefficient rings and the curve zeta function.
Section \ref{section: weighted linear series} constructs the ambient
stacks and computes their stable tail.
Section \ref{section: motivic height zeta function} proves rationality, large-weight, and inertia formulas.
Section \ref{section: counts} derives exact and bounded-height counts.
Section \ref{section: motivic stabilization} proves stabilization of the height moduli.
Section \ref{section: examples} treats genus-zero and genus-one bases, as well as projective space and the weighted line $\PPP(4,6)$ targets.

\subsection*{Acknowledgments} I would like to thank my advisor Dori Bejleri for his help and guidance.

\subsection*{AI Disclosure}
During the preparation of this paper, AI tools were used to assist with editing the manuscript and refinement of proofs, which in particular led to a simplification of the proof of Proposition \ref{proposition: universal homeomorphism}. The author takes full responsibility for the correctness of mathematical claims.
\section{Grothendieck rings and zeta functions}\label{section: grothendieck rings and zeta functions}
\subsection{Grothendieck rings}
The Grothendieck ring $\groth$ is generated by isomorphism classes $[X]$ of
finite-type $k$-varieties, subject to $[X]=[Z]+[X\setminus Z]$ for closed
subvarieties $Z\subseteq X$. Multiplication is induced by products over $k$.
Write $\LL=[\AA^1_k]$.

The Grothendieck ring $\Groth$ of finite-type algebraic stacks with affine
stabilizers has the analogous scissor relations, together with
$\{\EE\}=\LL^r\{\XX\}$ for a rank-$r$ vector bundle $\EE\to\XX$.
Ekedahl's localization
 theorem \cite[Theorem 1.2]{ekedahl} identifies
\begin{equation*}
 \Groth\simeq\groth[\LL^{-1},(\LL^j-1)^{-1}\colon j\geq1].
\end{equation*}
For any action of the special group $\GG_m$ on a finite-type
scheme $V$, the quotient stack satisfies
\begin{equation}\label{eq:quotient-class}
 \{[V/\GG_m]\}=\frac{[V]}{\LL-1} \in \Groth.
\end{equation}

\subsection{The coefficient ring}\label{section: grotuh}
Let $\grotuh$ be the quotient of $\groth$ by the ideal generated by
$[X]-[Y]$ for every universal homeomorphism $X\to Y$.
Let
\begin{equation*}
 \Grotuh = \grotuh[\LL^{-1},(\LL^j-1)^{-1}\colon j\geq1]
\end{equation*}
be the modified Grothendieck ring of stacks.
In characteristic zero, universal homeomorphisms between reduced finite-type
schemes are piecewise isomorphisms; hence $\groth = \grotuh$ \cite[Propositions 3.1 and 3.3]{nicaise} and $\Groth=\Grotuh$ in characteristic zero.

When $k=\FF_q$, the point-counting measure is
\begin{equation*}
 \#_q\{\XX\}=
 \sum_{[x]\in\pi_0\XX(\FF_q)}\frac1{|\Aut_{\FF_q}(x)|}.
\end{equation*}
Universal homeomorphisms of
varieties over $\FF_q$ induce bijections on rational points, so this measure
factors through $K_0^\mathrm{uh}(\Stck_{\FF_q})$; see also \cite[Proposition 4.1]{nicaise}.
\subsection{The motivic zeta function of a curve}
Kapranov's zeta function is
\[
 \mot(t)=\sum_{e\geq0}[\Sym^e C]t^e\in\groth\llbracket t\rrbracket.
\]
The Abel--Jacobi map $\Sym^e C\to\Pic^e C$ has fiber
$\PP H^0(C,L)$ over $[L]$. For $e\geq\max(0,2g-1)$, Riemann--Roch makes it the projectivization of a vector
bundle of rank $e-g+1$. Tensoring by $\OO_C(-ex_0)$ identifies
$\Pic^e C$ with $\Jac C$. Consequently, for $e\geq\max(0,2g-1)$
\begin{equation*}
 [\Sym^e C]=[\Jac C]\frac{\LL^{e-g+1}-1}{\LL-1}.
\end{equation*}
This allows Kapranov to show that $\mot(t)$ is rational \cite[Theorem 1.1.9]{kapranov}.

\begin{prop}\label{proposition: motivic zeta function of C is rational}
There is a polynomial $\kapnum(t)\in\groth[t]$ of degree $2g$,
with $\kapnum(0)=1$, such that
\begin{equation*}
 \mot(t)=\frac{\kapnum(t)}{(1-t)(1-\LL t)}.
\end{equation*}
\end{prop}
\begin{proof}
Summing $[\Sym^e C] t^e$ for $e\geq\max(0,2g-1)$ gives a rational function with denominator $(1-t)(1-\LL t)$.
When $g \geq 1$, the remaining terms have degree $2g - 2$,
so $(1-t)(1-\LL t)\mot(t)$ is a polynomial of degree at most $2g$. The coefficient of $t^{2g}$ turns out to be $\LL^g$, so the degree is exactly $2g$.
For $g=0$, the rational point identifies $C$ with $\PP^1$,
and the assertion follows from the next example.
\end{proof}

\begin{ex}\label{example: kapranov zeta function when g = 0}
If $g=0$, then $C\simeq\PP^1$, $\Sym^e C\simeq\PP^e$, and
\[
 \mot(t)=\frac1{(1-t)(1-\LL t)},\qquad \kapnum(t)=1.
\]
If $g=1$, then $C\simeq \Jac C$ using $x_0$, and
$\kapnum(t)=1+([C]-1-\LL)t+\LL t^2$.
\end{ex}

\begin{rmk}\label{remark: motivic zeta when k = F_q}
Over $\FF_q$, write $P_C(t)=\#_q\kapnum(t)$. Then the Hasse--Weil zeta function $\hw(t)$ of $C$ is given by
\begin{equation*}
 \hw(t)=\#_q\mot(t)=\frac{P_C(t)}{(1-t)(1-qt)},\qquad
 P_C(t)=\det(1-t\Frob_q\mid H^1_{\et}(C_{\overline{\FF}_q},\QQ_\ell)),
\end{equation*}
where $\ell\ne\ch\FF_q$ and $\Frob_q$ is geometric Frobenius.
By the Riemann hypothesis over finite fields, $P_C$ is an integer polynomial of degree $2g$ with constant term 1, and its reciprocal roots have complex
absolute value $q^{1/2}$.
\end{rmk}

\section{Weighted linear series and height moduli}\label{section: weighted linear series}
Fix an integer $N \geq 0$ and a tuple $\vec\lambda=(\lambda_0,\ldots,\lambda_N)$ of positive integers. Put
\[
 \lvert\vec\lambda\rvert=\sum_i\lambda_i,\qquad
 \kappa=\lcm_i\lambda_i,\qquad \delta=\gcd_i\lambda_i.
\]
As throughout the paper, we assume $\lvert\vec\lambda\rvert>1$ and
$\ch k\nmid\kappa$.
The weighted projective stack is
\[
 \PPP(\vec\lambda)=[(\AA^{N+1}_k\setminus\{0\})/\GG_m],\qquad
 u\cdot(x_i)=(u^{\lambda_i}x_i).
\]
The stabilizer of a geometric point with nonzero coordinate set $S$ is
$\mu_{d_S}$, where $d_S=\gcd(\lambda_i\colon i\in S)$.
The generic stabilizer is $\mu_\delta$.

A nonzero weighted linear series on $C$ is a tuple $(L,s_0,\ldots,s_N)$,
where $L$ is a line bundle and $s_i\in H^0(C,L^{\otimes\lambda_i})$ are
not all zero. An isomorphism is an isomorphism of line bundles carrying
each section to the corresponding section under the induced tensor power.
The series is minimal if, at every closed point $x$ of the geometric curve,
\begin{equation*}
 \min_i\left\lfloor\frac{\ord_x(s_i)}{\lambda_i}\right\rfloor=0.
\end{equation*}
We set $\ord_x(0)=+\infty$.
For a minimal series, its logarithmic height is $\deg L$.

Bejleri--Park--Satriano \cite[Theorems 3.3 and 5.1]{bps} identify
$K$-points of $\PPP(\vec\lambda)$, for $K=k(C)$, with minimal weighted
linear series on $C$. The degree of $L$ is the stacky $\OO(1)$-height
of \cite{eszb}. The correspondence preserves automorphisms.
Since at least
one of their positive powers has a nonzero section, the line bundles occurring here have nonnegative degree.

\subsection{The ambient stack}
For a $k$-scheme $T$, let $\WW_n(T)$ be the groupoid of line bundles
$L$ on $C_T=C\times_k T$ of relative degree $n$, with sections
$s_i\in H^0(C_T,L^{\lambda_i})$ whose restrictions are not all zero
on any geometric fiber of $C_T\to T$.
Let $\WWW[n]\subseteq\WW_n$ be the minimal locus, with minimality
required on every geometric fiber. Set
\[
 Z_{\vec\lambda,C}(t)=\sum_{n\geq0}\{\WWW[n]\}t^n.
\]

Fix the normalized Poincar\'e bundle $\mathscr P$ on $C\times \Jac C$,
rigidified along $\{x_0\}\times \Jac C$. Identify
$\Pic^n C$ with $\tau_n(\Pic^n C) \simeq \Jac C$ by sending $L$ to $L(-nx_0)$. Let $\pi_1$ and $\pi_2$ be the first and the second projections from $C \times \Pic^n C$, respectively. Then
\begin{equation*}
 \mathscr P_n=(\id_C\times\tau_n)^*\mathscr P
              \otimes\pi_1^*\OO_C(nx_0)
\end{equation*}
is a universal degree-$n$ line bundle.
A sufficiently large fixed effective divisor $D$ on $C$ makes
$R^1\pi_{2, *}(\mathscr P_n^{\lambda_i}(D))=0$ for every $i$.
The scheme-theoretic kernel of the induced morphism between the total spaces of
$\pi_{2, *}\mathscr P_n^{\lambda_i}(D)$ and
$\pi_{2, *}(\mathscr P_n^{\lambda_i}(D)|_D)$ represents sections
of $\mathscr P_n^{\lambda_i}$, and this construction commutes with arbitrary base change.
Taking these kernels together and removing the zero tuple gives a
finite-type scheme $V_n$ over $\Pic^n C$.
Quotienting by the action of $\GG_m$ on the rigidification,
\begin{equation}\label{eq:ambient-quotient} %
 \WW_n\simeq[V_n/\GG_m],
\end{equation}
where the sections have weights $\lambda_i$.
This also supplies quotient presentations for all the invariant locally
closed substacks used below; compare \cite[\S4.1]{bps}.

Put
\begin{equation*}
 c_0=\max\left\{0,\left\lceil\frac{2g-1}{\lambda_{\min}}\right\rceil\right\},
 \quad r_n=n\lvert\vec\lambda\rvert+(N+1)(1-g),\quad d_n=n\lvert\vec\lambda\rvert+N(1-g).
\end{equation*}

\begin{prop}\label{proposition: riemann-roch threshold}
For $n\geq c_0$,
\begin{equation*}
 \dim\WW_n=d_n,\qquad
 \{\WW_n\}=[\Jac C]\frac{\LL^{r_n}-1}{\LL-1} \in \Groth.
\end{equation*}
\end{prop}
\begin{proof}
For every $i$, $\deg L^{\lambda_i}=\lambda_i n>2g-2$.
Thus $E_{i,n}=\pi_{2, *}\mathscr P_n^{\lambda_i}$ is locally free of rank
$\lambda_i n+1-g$, and commutes with arbitrary base change.
Writing $E_n=\bigoplus_i E_{i,n}$, we have
$\WW_n\simeq[(E_n\setminus0)/\GG_m]$ with the indicated weights.
Its class is $[\Pic^n C](\LL^{r_n}-1)/(\LL-1)$ by Equation \eqref{eq:quotient-class}, and its dimension is
$g+r_n-1=d_n$. Finally $\Pic^n C\simeq \Jac C$ via $\tau_n$.
\end{proof}

\begin{cor}\label{corollary: zeta function of W_n}
Define
\begin{align*}
 Q_{\vec\lambda,C}(t)
 ={}&(1-t)(1-\LL^{\lvert\vec\lambda\rvert} t)
        \sum_{n=0}^{c_0-1}\{\WW_n\}t^n\\
 &+\frac{[\Jac C]t^{c_0}}{\LL-1}
       \bigl[\LL^{r_{c_0}}(1-t)-(1-\LL^{\lvert\vec\lambda\rvert} t)\bigr].
\end{align*}
Then $\deg Q_{\vec\lambda,C}\leq c_0+1$, and
\begin{equation*}
 \sum_{n = 0}^\infty \{\WW_n\}t^n=
 \frac{Q_{\vec\lambda,C}(t)}{(1-t)(1-\LL^{\lvert\vec\lambda\rvert} t)} \in \Groth(t).
\end{equation*}
\end{cor}
\begin{proof}
Proposition \ref{proposition: riemann-roch threshold} gives
\[
 \sum_{n = c_0}^\infty \{\WW_n\}t^n
 =\frac{[\Jac C]t^{c_0}}{\LL-1}
    \left(\frac{\LL^{r_{c_0}}}{1-\LL^{\lvert\vec\lambda\rvert} t}-\frac1{1-t}\right).
\]
Adding the terms with $n<c_0$ and taking a common denominator proves the claim.
\end{proof}

\section{Minimality and the motivic height zeta function}\label{section: motivic height zeta function}
Let $(L, s_0, \dots, s_N)$ be a $\vec\lambda$-weighted linear series on $C_{\bar k}$. Put
$\bar\lambda_i=\kappa/\lambda_i$. Then every
$s_i^{\bar\lambda_i}$ belongs to $H^0(C_{\bar k},L^\kappa)$.
Their common zero divisor, called the normalized base divisor, is given by $D(s_i)=\sum_x b_x[x]$ where $b_x=\min_i\{\bar\lambda_i\ord_x(s_i)\}$.
The maximal removable divisor of $(L, s_i)$ is
\begin{equation*}
 E(s_i)=\sum_x q_x[x],\qquad
 q_x=\lfloor{b_x}/{\kappa}\rfloor
     =\min_i\left\lfloor\frac{\ord_x(s_i)}{\lambda_i}\right\rfloor.
\end{equation*}
Its degree $e$ is at most $n$, since $\deg D(s_i)\leq\kappa n$.
Division by the canonical sections of $\lambda_iE$ produces
a degree $n-e$ minimal series of $L(-E)$.
Conversely, multiplying a minimal series by the canonical sections of $\lambda_i E'$ for any effective divisor $E'$ gives maximal defect
exactly $E'$.

\begin{lem}\label{lemma:finite-incidence}
For $0\leq e\leq n$, let $\HHH_{n,e}$ parametrize series
$(L,s_i)\in\WW_n$ with a relative effective divisor $E$ of
degree $e$ satisfying $s_i|_{\lambda_iE}=0$ for all $i$.
Then
\[
 \HHH_{n,e}\simeq\WW_{n-e}\times\Sym^e C,
\]
and the forgetful morphism
$\pi_{n,e}\colon\HHH_{n,e}\to\WW_n$ is finite and representable by schemes.
\end{lem}
\begin{proof}
Let $S=\WW_n\times\Sym^e C$, and let
$\Delta_e\subset C\times S$ be the universal effective divisor. Denote by $\mathcal L$ the pullback to $C\times S$ of the universal line bundle on $C\times\mathcal W_n$, and by $\tilde s_i$ its universal sections.

The morphism $p_i\colon\lambda_i\Delta_e\to S$ is finite locally free of
degree $\lambda_i e$. The restriction of $\tilde s_i$ is a section of the vector bundle $p_{i,*}\bigl(\mathcal L^{\lambda_i}|_{\lambda_i\Delta_e}\bigr)$
on $S$. Its zero locus is closed. Consequently, the common zero locus $\mathcal H_{n,e}$ of $\tilde s_i$ is a closed substack of $\mathcal W_n\times\Sym^e C$. Since $\Sym^e C$ is projective over $k$, the projection $\WW_n\times\Sym^e C \to \WW_n$ is representable and proper. As closed immersions are also representable and proper, the same holds for their composition $\pi_{n,e}\colon\HHH_{n,e}\to\WW_n$.

For a relative effective Cartier divisor $E$ of degree $e$, the exact sequence
\[
 0\longrightarrow (L(-E))^{\lambda_i}
 \longrightarrow L^{\lambda_i}
 \longrightarrow L^{\lambda_i}|_{\lambda_iE}\longrightarrow0
\]
gives a unique section $s_i'$ with $s_i=\sigma_E^{\lambda_i}s_i'$. Conversely, if $(L',s_i')\in\WW_{n-e}(T)$, then every such $E$ induces a $T$-point $(L'(E),\sigma_E^{\lambda_i}s_i')$ of $\WW_n$.
These constructions preserve the nonzero-fiber condition, commute with
base change, and are inverse on objects and isomorphisms.

Over a geometric point $(L,s_i)$, the possible divisors are
exactly the degree-$e$ effective subdivisors of $E(s_i)$.
Therefore, $\pi_{n,e}$ has finite geometric fibers, so it is finite \cite[\href{https://stacks.math.columbia.edu/tag/02LS}{Tag 02LS}]{stacks-project}.
\end{proof}

Let $\VV_e \subset \WW_n$ be the image of $\pi_{n,e}$ with its reduced induced
structure. Set $\VV_{n+1}=\varnothing$.
Then
\[
 \WW_n^{\red}=\VV_0\supseteq\VV_1\supseteq\cdots\supseteq\VV_{n+1},
\]
gives a finite locally closed stratification $\TT_e=\VV_e\setminus\VV_{e+1}$.

\begin{rmk}
    The complement of $\VV_1$ is $\WWW[n]$. In particular, $\WWW[n]$ is an open substack of $\WW_n$.
\end{rmk}

\begin{prop}\label{proposition: universal homeomorphism}
Multiplication of a minimal series of degree $n - e$ with an effective divisor of degree $e$ induces a representable finite universal homeomorphism
\begin{equation*}
 \varphi_{n,e}\colon
 (\WWW[n-e]\times\Sym^e C)^{\red}\longrightarrow\TT_e.
\end{equation*}
In particular,
\[ \{\TT_e\} = \{\WWW[n-e]\} [\Sym^e C] \in \Grotuh. \]
\end{prop}
\begin{proof}
Use Lemma \ref{lemma:finite-incidence} to identify $\HHH_{n,e}$ with
$\WW_{n-e}\times\Sym^e C$. Then $\HHH_{n,e}\times_{\WW_n}\TT_e$ and $\WWW[n-e]\times\Sym^e C$ have the same
underlying locally closed subset of $\HHH_{n,e} \simeq \WW_{n-e}\times\Sym^e C$, and their reductions
are canonically isomorphic.

The morphism
$\HHH_{n,e}\times_{\WW_n}\TT_e\to\TT_e$ is finite by base change.
Reduction preserves finiteness. Hence
$\varphi_{n,e}$ is finite and representable.
Every fiber above a geometric point $(L, s_i)$ consists of exactly one point, namely $((L(-E(s_i)), s'_i), E(s_i))$. Thus $\varphi_{n,e}$ is surjective and universally
injective. A finite surjective universally injective morphism is a
universal homeomorphism; this can be checked on scheme atlases
\cite[\href{https://stacks.math.columbia.edu/tag/01S4}{Tags 01S4} and \href{https://stacks.math.columbia.edu/tag/04DF}{04DF}]{stacks-project}.

By the quotient presentation \eqref{eq:ambient-quotient}, $\varphi_{n, e}$ is induced by a $\GG_m$-equivariant universal homeomorphism of schemes. The classes of these schemes agree in $\grotuh$, so Equation \eqref{eq:quotient-class} completes the proof since reductions do not change the class of a stack.
\end{proof}

\begin{cor}\label{corollary: W is a convolution of W^min and Sym}
The class of the ambient stack $\{\WW_n\} \in \Grotuh$ can be written as a convolution
\begin{equation*}
 \{\WW_n\}=\sum_{e=0}^n\{\WWW[n-e]\}[\Sym^e C]
\end{equation*}
of the height moduli $\WWW[n]$ and the symmetric powers $\Sym^e C$ of $C$. In particular,
\[ \sum_{n = 0}^\infty \{\WW_n\} t^n = Z_{\vec\lambda, C}(t) \mot(t) \in \Grotuh(t). \]
\end{cor}

\begin{thm}\label{thm:fac-of-mot-ht-zeta}
Let $Q_{\vec\lambda,C}(t)$ be the polynomial in Corollary \ref{corollary: zeta function of W_n}.
Then, in $\Grotuh(t)$,
\begin{equation*}
 Z_{\vec\lambda,C}(t)
 =\frac{Q_{\vec\lambda,C}(t)(1-\LL t)}
        {\kapnum(t)(1-\LL^{\lvert\vec\lambda\rvert} t)}.
\end{equation*}
In particular, $Q_{\vec\lambda,C}$ has degree at most $c_0+1$ and is
determined by $g$, the weights, $[\Jac C] \in \groth$, and the finitely many ambient
classes $\{\WW_0\},\ldots,\{\WW_{c_0-1}\}$.
\end{thm}
\begin{proof}
Divide Corollary \ref{corollary: W is a convolution of W^min and Sym} by $\mot(t)$ with constant coefficient $1$. Then use Corollary \ref{corollary: zeta function of W_n}
and Proposition \ref{proposition: motivic zeta function of C is rational}.
\end{proof}

For a nonempty subset $S\subseteq\{0,\ldots,N\}$, put
$d_S=\gcd(\lambda_i \colon i\in S)$, and write $(\Jac C)[d_S]$ for the kernel of the multiplication by $d_S$ map $[d_S] \colon \Jac C \to \Jac C$ on the Jacobian of $C$.

\begin{prop}\label{proposition:degree-zero}
The class of $\WW_0=\WWW[0]$ in $\Groth$ is given by
\begin{equation*}
 \{\WW_0\}
 =\sum_{\varnothing\ne S\subseteq\{0,\ldots,N\}}
       [\Jac C[d_S]](\LL-1)^{|S|-1}.
\end{equation*}
\end{prop}
\begin{proof}
A nonzero global section of a degree-zero line bundle on an integral proper curve is nowhere vanishing. Hence every geometric object of $\WW_0$ has
zero normalized base divisor and is minimal.

Stratify $\WW_0$ by the exact nonzero coordinate set $S$. Scheme-theoretically,
require $s_i=0$ for $i\notin S$ and require $s_i$ to be fiberwise nonzero
for $i\in S$. The latter sections are nowhere vanishing on the entire
family, since their maps from the structure sheaf are isomorphisms on
all fibers, and hence at every stalk by Nakayama's lemma.
The resulting locally closed substacks $\WW_0^S$ form a stratification
for the scissor relation.
Their underlying line-bundle classes lie in
\[
 \bigcap_{i\in S}\ker([\lambda_i])=(\Jac C)[d_S].
\]

Let $B=(\Jac C)[d_S]$ and restrict the normalized Poincar\'e bundle
$\mathscr P$ to $C\times B$. The universal property for rigidified
line bundles gives
\[
 (\id_C\times[m])^*\mathscr P\simeq\mathscr P^m.
\]
For $i\in S$, the map $[\lambda_i]$ vanishes on $B$, so $\mathscr P^{\lambda_i}|_{C\times B}\simeq\OO_{C\times B}$.
Moreover, $(\pi_T)_*\OO_{C\times T}=\OO_T$ for every $k$-scheme
$T$, because $C$ is proper and geometrically connected. Thus the
nonzero sections of each rigidified power are parametrized by
$B\times\GG_m$. All sections use the same line bundle, so their
parameter space is the fiber product over $B$, namely
$B\times\GG_m^{|S|}$.
Quotienting by the $\GG_m$-action on the rigidification gives
\[
 \WW_0^S\simeq[(B\times\GG_m^{|S|})/\GG_m],
\]
where $\GG_m$ acts trivially on $B$ and with weight $\lambda_i$ on
coordinate $i$. Summing Formula \eqref{eq:quotient-class} over $\varnothing \neq S \subseteq \{0, \dots, N\}$ proves the result.
\end{proof}

\begin{cor}\label{corollary: high weight}
Suppose $g\geq1$ and $\lambda_{\min}\geq2g-1$. Put
$r=\lvert\vec\lambda\rvert+(N+1)(1-g)$. Then
\begin{align*}
 Q_{\vec\lambda,C}(t)
 &=\{\WW_0\}+\left([\Jac C]\frac{\LL^r-1}{\LL-1}-(1+\LL^{\lvert\vec\lambda\rvert})\{\WW_0\}\right)t\\
 &\hspace{1.5em}+\left(\LL^{\lvert\vec\lambda\rvert}\{\WW_0\}+[\Jac C]\frac{\LL^{\lvert\vec\lambda\rvert}-\LL^r}{\LL-1}\right)t^2,
\end{align*}
where $\{\WW_0\} \in \Groth$ is given explicitly by Proposition \ref{proposition:degree-zero}.
\end{cor}
\begin{proof}
Here $c_0=1$. Substitute Proposition \ref{proposition:degree-zero}
into Corollary \ref{corollary: zeta function of W_n} and expand.
\end{proof}

\begin{rmk}
The torsion schemes $(\Jac C)[d_S]$ are finite \'etale under our assumptions on $\ch k$. Over an algebraically closed field their classes
are $d_S^{2g}$.
\end{rmk}
\begin{rmk}\label{remark: elliptic Q}
For $g=1$, Corollary \ref{corollary: high weight} applies to every weight tuple $\vec\lambda$
and simplifies to
\begin{equation*}
 Q_{\vec\lambda,C}(t)
 =\{\WW_0\}(1-t)(1-\LL^{\lvert\vec\lambda\rvert} t)+[C][\PP^{\lvert\vec\lambda\rvert-1}]t.
\end{equation*}
\end{rmk}

\subsection{Inertia}
Let $\GGG$ be the set of closed points of the finite \emph{\'etale} group
scheme
\[
 \mu_\kappa=\Spec k[z]/(z^\kappa-1).
\]
For $\gamma\in\GGG$, write $k_\gamma$ for its residue field and
$\zeta_\gamma$ for the image of $z$ in $k_\gamma^\times$.
Let $r_\gamma$ be the order of $\zeta_\gamma$, and put
\[
 I_\gamma=\{i\colon r_\gamma\mid\lambda_i\},\qquad
 \vec\lambda_\gamma=(\lambda_i)_{i\in I_\gamma}.
\]
Any $k_\gamma$-stack below is viewed as a $k$-stack by
composition with $\Spec k_\gamma\to\Spec k$.

\begin{lem}\label{lemma: decomposition of inertia}
There is an isomorphism of $k$-stacks
\begin{equation*}
 \III\WWW[n,C](\vec\lambda)
 \simeq\coprod_{\substack{\gamma\in\GGG\\I_\gamma\ne\varnothing}}
          \WWW[n,C_{k_\gamma}](\vec\lambda_\gamma).
\end{equation*}
\end{lem}
\begin{proof}
An automorphism of a line bundle on $C_T$ is multiplication by a unit
$u\in\Gamma(T,\OO_T)^\times$, since $(\pi_T)_*\OO_{C_T}=\OO_T$.
It fixes the series precisely when
$(u^{\lambda_i}-1)s_i=0$ for every $i$.
These equations imply $u^\kappa=1$.
Indeed, in the quotient presentation \eqref{eq:ambient-quotient},
write the sections in local coordinates of the vector bundles used to
construct $V_n$. Their coefficient functions generate the unit ideal
locally on the complement of the zero tuple. Since
$u^\kappa-1$ is divisible by every $u^{\lambda_i}-1$, it annihilates
all those coefficients and hence is zero.

Being a finite \'etale scheme, $\mu_\kappa$ is the disjoint union of the spectra
of its residue fields $\Spec k_\gamma$. The stabilizer of every $\vec\lambda$-weighted linear series is contained in $\mu_\kappa$.
Pull back the decomposition of $\mu_\kappa$ along the projection
$\III\WWW[n]\to\mu_\kappa$.
On the part indexed by $\gamma$, the fixed-section equations are
\[
 (\zeta_\gamma^{\lambda_i}-1)s_i=0,
\]
where $\zeta_\gamma^{\lambda_i} - 1$ is zero for $i\in I_\gamma$ and is an invertible scalar
for $i\notin I_\gamma$. Thus the latter coordinates vanish and the
former are unrestricted, apart from not all being zero.
Discarding the sections $s_i = 0$ for $i \notin I_\gamma$ does not affect the minimality nor the degree, but gives us a minimal $\vec\lambda_\gamma$-weighted linear series on $C_{k_\gamma}$. This is the fixed-coordinate
inertia mechanism of \cite[Proposition 3.5]{han-park} and
\cite[Lemma 8.8]{bps}.
\end{proof}

For the retained $\gamma$, define
\[
 R_\gamma(t)=\sum_{n\geq0}
   \{\WWW[n,C_{k_\gamma}](\vec\lambda_\gamma)\}t^n \in \Grotuh\llbracket t \rrbracket.
\]
Then
\[ R_\gamma(t) = [\Spec k_\gamma] Z_{\vec\lambda_\gamma, C}(t) \in \Grotuh(t) \]
since $\WWW[n, C_{k_\gamma}](\vec\lambda_\gamma) = \WWW[n, C](\vec\lambda_\gamma) \times_k \Spec k_\gamma$.
\begin{thm}\label{thm:fac-of-inertia}
In $\Grotuh(t)$,
\begin{align*}
 \III Z_{\vec\lambda,C}(t)
 \coloneqq\sum_{n\geq0}\{\III\WWW[n,C](\vec\lambda)\}t^n
 =\sum_{\substack{\gamma\in\GGG\\k_\gamma=k,\\I_\gamma\ne\varnothing}}
     \frac{(1-\LL t)Q_{\vec\lambda_\gamma,C}(t)}
     {\kapnum(t)(1-\LL^{\lvert\vec\lambda_\gamma\rvert}t)}
   +\sum_{\substack{\gamma\in\GGG\\k_\gamma\ne k,\\I_\gamma\ne\varnothing}}
      R_\gamma(t).
\end{align*}
The coefficients of $R_\gamma(t)$ have no $k$-points.
If all $\kappa$-th roots of unity lie in $k$, then
\begin{equation*}
 \III Z_{\vec\lambda,C}(t)
 =\sum_{\substack{r\mid\kappa\\I_r\ne\varnothing}}
       \varphi(r)Z_{\vec\lambda^{(r)},C}(t),\qquad
 I_r=\{i\colon r\mid\lambda_i\},\quad
 \vec\lambda^{(r)} = (\lambda_i)_{i \in I_r},
\end{equation*}
and this series is rational.
\end{thm}
\begin{proof}
Sum Lemma \ref{lemma: decomposition of inertia} in $n$ and apply
Theorem \ref{thm:fac-of-mot-ht-zeta} to the rational sectors.
A $k$-point of a stack over $\Spec k_\gamma$ would give a $k$-algebra
map $k_\gamma\to k$, which is impossible when $[k_\gamma : k]>1$.
If $\mu_\kappa \subseteq k$, there are $\varphi(r)$ roots of exact order $r$,
and each has the same fixed-coordinate subtuple.
\end{proof}

\begin{rmk}
Our formulation parallels \cite[Theorem 8.9 and Remark 8.10]{bps}.
\end{rmk}

\section{Arithmetic specialization over finite fields}\label{section: counts}
Throughout this section $k=\FF_q$, $K=\FF_q(C)$, and
$\ch\FF_q\nmid\kappa$. Put $h=|(\Jac C)(\FF_q)|$. Define the weighted
mass of the height-$n$ moduli and the number of isomorphism classes in $\WWW[n](\FF_q)$ as
\[
 N_n^\wt(\vec\lambda)=\#_q\{\WWW[n](\vec\lambda)\},\qquad
 N_n(\vec\lambda)=|\pi_0\WWW[n](\vec\lambda)(\FF_q)|.
\]

\subsection{From weighted mass to isomorphism classes}
\begin{lem}\label{lemma: inertia = number of classes}
For a finite groupoid $\AAA$, one has
$\#_q(\III\AAA)=|\pi_0\AAA|$.
\end{lem}
\begin{proof}
Put $G = \Aut(x)$ for an isomorphism class $[x]$ of $\AAA$.
The inertia of $x$ is the conjugation groupoid $[G/G]$, with mass
\[
 \sum_{[u]}\frac1{|C_G(u)|}
 =\frac1{|G|}\sum_{[u]}|[u]|=1,
\]
where $[u]$ runs over the conjugacy classes of $G$.
Summing over $[x]$ proves the assertion.
\end{proof}
\begin{rmk}
    For the stack-theoretic point-count identity, see also \cite[Theorem 1.1]{han-park}.
\end{rmk}

Define a set of positive integers
\begin{equation*}
 D_q=\{r\colon r\mid\gcd(\kappa,q-1),\ I_r\ne\varnothing\},\qquad
 I_r=\{i\colon r\mid\lambda_i\}.
\end{equation*}
Equivalently, $D_q$ is the set of orders of roots of unity in $\FF_q$ that fix at least one weighted coordinate. For $r\in D_q$, write
$\vec\lambda^{(r)}=(\lambda_i)_{i\in I_r}$.
\begin{prop}\label{proposition: weighted to unweighted}
For every $n\geq0$,
\begin{equation*}
 N_n(\vec\lambda)=
 \sum_{r\in D_q}\varphi(r)N_n^\wt(\vec\lambda^{(r)}).
\end{equation*}
\end{prop}
\begin{proof}
Lemma \ref{lemma: inertia = number of classes} identifies $N_n$ with
$\#_q\{\III\WWW[n]\}$. In Lemma \ref{lemma: decomposition of inertia}, only sectors
with residue field $\FF_q$ have $\FF_q$-points. The cyclic group
$\FF_q^\times$ has $\varphi(r)$ roots of exact order $r$ for every $r\mid q-1$, and none otherwise.
\end{proof}

\subsection{Exact coefficients and Frobenius terms}\label{section:exact-counts}
Write
\[
 Q^q_{\vec\lambda,C}(t)=\#_q Q_{\vec\lambda,C}(t)\in\QQ[t],\qquad
 Z_{\vec\lambda, C}^q(t)=\sum_{n\geq0}N_n^\wt(\vec\lambda)t^n.
\]
Theorem \ref{thm:fac-of-mot-ht-zeta} gives
\begin{equation*}
 Z_{\vec\lambda, C}^q(t)=
 \frac{(1-qt)Q^q_{\vec\lambda,C}(t)}{(1-q^{\lvert\vec\lambda\rvert}t)P_C(t)}.
\end{equation*}
Factor $P_C(t)=\prod_\alpha(1-\alpha t)^{m_\alpha}$ over $\CC$, where $\alpha$ runs over the distinct reciprocal roots of $P_C(t)$.
Let $E_{\vec\lambda, C}^q(t)$ be the polynomial part of
$Z_{\vec\lambda, C}^q(t)$. Comparing $\deg Q\leq c_0+1$,
$\deg P_C=2g$, and $c_0\leq2g-1$ for $g\geq1$, polynomial division gives
\begin{equation*}
 \deg E_{\vec\lambda, C}^q\leq
 \begin{cases}1,&g=0,\\0,&g\geq1,\end{cases}
\end{equation*}
Write $E_{\vec\lambda, C}^q(t) = e_{\vec\lambda, 0} + e_{\vec\lambda, 1} t$. Set $e_{\vec\lambda, n} = 0$ for $n \geq 2$.

\begin{thm}\label{theorem: weighted count}
Define
\begin{gather*}
 \lead{\vec\lambda}
   =\frac{h q^{(N+1)(1-g)}}{(q-1)\zeta_C(\lvert\vec\lambda\rvert)}>0,\qquad
 H_{\vec\lambda,\alpha}(t)
   =(1-\alpha t)^{m_\alpha}Z_{\vec\lambda, C}^q(t),\\
 B_{\vec\lambda,\alpha,j}
   =\frac{H_{\vec\lambda,\alpha}^{(m_\alpha-j)}(\alpha^{-1})}
       {(m_\alpha-j)!(-\alpha)^{m_\alpha-j}}
       \qquad(1\leq j\leq m_\alpha).
\end{gather*}
For every $n\geq0$,
\begin{equation*}
  N_n^\wt(\vec\lambda)=\lead{\vec\lambda}q^{n\lvert\vec\lambda\rvert}
  +\sum_\alpha\sum_{j=1}^{m_\alpha}B_{\vec\lambda,\alpha,j}
           \binom{n+j-1}{j-1}\alpha^n+e_{\vec\lambda,n}.
\end{equation*}
\end{thm}
\begin{proof}
Since $q^{|\vec\lambda|} > |\alpha| = q^{1/2}$ for every $\alpha$, the possible pole $q^{-\lvert\vec\lambda\rvert}$ is distinct from all $\alpha^{-1}$.
Applying $\#_q$ to Corollary \ref{corollary: zeta function of W_n} gives
\[
 \#_q \left(\sum_{n = 0}^\infty \{\WW_n\} t^n\right)
 =\sum_{n<c_0}\#_q\{\WW_n\}t^n
 +\frac{h t^{c_0}}{q-1}
       \left(\frac{q^{c_0\lvert\vec\lambda\rvert+(N+1)(1-g)}}{1-q^{\lvert\vec\lambda\rvert}t}-\frac1{1-t}\right).
\]
The coefficient of $(1-q^{\lvert\vec\lambda\rvert}t)^{-1}$ in its principal part is
$h q^{(N+1)(1-g)}/(q-1)$. The Hasse--Weil zeta function $\hw(t) = \#_q \mot(t)$ is regular and nonzero at $q^{-\lvert\vec\lambda\rvert}$. Theorem \ref{thm:fac-of-mot-ht-zeta} gives $\lead{\vec\lambda}$.

The function $H_{\vec\lambda,\alpha}$ is regular at $\alpha^{-1}$.
Taylor expansion in $1-\alpha t$ gives $B_{\vec\lambda, \alpha, j}$
and hence the complete partial-fraction decomposition
\begin{equation*}
 Z_{\vec\lambda, C}^q(t)
 =E_{\vec\lambda, C}^q(t)+\frac{\lead{\vec\lambda}}{1-q^{\lvert\vec\lambda\rvert}t}
  +\sum_\alpha\sum_{j=1}^{m_\alpha}
       \frac{B_{\vec\lambda,\alpha,j}}{(1-\alpha t)^j}.
\end{equation*}
Using $(1-\alpha t)^{-j}=\sum_{n\geq0}\binom{n+j-1}{j-1}\alpha^nt^n$
completes the proof.
\end{proof}

\begin{thm}\label{theorem: unweighted count}
Define
\[
 \epsilon_n=\sum_{r\in D_q}\varphi(r)e_{\vec\lambda^{(r)}, n},
 \qquad
 \beta_{\alpha,j}=\sum_{r\in D_q}
       \varphi(r)B_{\vec\lambda^{(r)},\alpha,j}.
\]
For every $n\geq0$,
\begin{equation*}
 N_n(\vec\lambda)
 =\sum_{r\in D_q}\varphi(r)\lead{\vec\lambda^{(r)}}q^{n\lvert\vec\lambda^{(r)}\rvert}
  +\sum_\alpha\sum_{j=1}^{m_\alpha}\beta_{\alpha,j}
       \binom{n+j-1}{j-1}\alpha^n+\epsilon_n.
\end{equation*}
Moreover,
\begin{equation*}
 N_n(\vec\lambda)\sim
 \gcd(\delta,q-1)\lead{\vec\lambda}q^{n\lvert\vec\lambda\rvert}.
\end{equation*}
\end{thm}
\begin{proof}
Every contributing subtuple has weight sum greater than one.
Thus Theorem \ref{theorem: weighted count} applies to every term of
Proposition \ref{proposition: weighted to unweighted}. The exponent $\lvert\vec\lambda^{(r)}\rvert$ equals $\lvert\vec\lambda\rvert$ precisely when
$r\mid\delta$. The identity
$\sum_{r\mid\gcd(\delta,q-1)}\varphi(r)=\gcd(\delta,q-1)$ gives the
leading coefficient. Every proper sector has $\lvert\vec\lambda^{(r)}\rvert<\lvert\vec\lambda\rvert$ while
$|\alpha|=q^{1/2}<q^{\lvert\vec\lambda\rvert}$, proving the claimed asymptotic.
\end{proof}

\begin{cor}\label{corollary: exact count when g = 0}
If $g=0$, then, for every $n\geq2$,
\[
 N_n^\wt(\vec\lambda)=\lead{\vec\lambda}q^{n\lvert\vec\lambda\rvert},\qquad
 N_n(\vec\lambda)=\sum_{r\in D_q}
       \varphi(r)\lead{\vec\lambda^{(r)}}q^{n\lvert\vec\lambda^{(r)}\rvert}.
\]
\end{cor}
\begin{proof}
Here $P_C(t)=1$, so there are no Frobenius terms. If $n \geq 2$, then the polynomial corrections also vanish.
\end{proof}

\begin{cor}\label{corollary: exact count when g > 0}
Suppose $g>0$, and put $M=\max_\alpha m_\alpha$.
For $n\geq1$,
\begin{gather*}
 N_n^\wt(\vec\lambda)
 =\lead{\vec\lambda}q^{n\lvert\vec\lambda\rvert}
     +O_{C,\vec\lambda,q}\bigl(n^{M-1}q^{n/2}\bigr),\qquad
 N_n(\vec\lambda)
 =\sum_{r\in D_q}\varphi(r)\lead{\vec\lambda^{(r)}}q^{n\lvert\vec\lambda^{(r)}\rvert}
     +O_{C,\vec\lambda,q}\bigl(n^{M-1}q^{n/2}\bigr).
\end{gather*}
If $P_C$ has simple roots, the errors are $O_{C,\vec\lambda,q}(q^{n/2})$.
\end{cor}
\begin{proof}
The binomial coefficient in Theorem \ref{theorem: weighted count} is a polynomial
of degree $j-1$ in $n$, while every reciprocal root has modulus $q^{1/2}$.
Sum the finitely many terms. Notice that $E_{\vec\lambda, C}^q$ is a constant.
\end{proof}

\subsection{Bounded height}\label{section:bounded-height}
For $B\geq1$, set $m = \lfloor \log_q B \rfloor$. For a $K$-rational point $P$ of $\PPP(\vec\lambda)$, let $H(P)$ be the multiplicative height of the associated minimal $\vec\lambda$-weighted linear series. Put
\[
 N(B, \PPP(\vec\lambda)(K))=
 \bigl|\{P \in\PPP(\vec\lambda)(K)\colon H(P)\leq B\}\bigr|.
\]
For $j\geq1$, define the explicit finite sum
\[
 S_{\alpha,j}(m)=\sum_{n=0}^m\binom{n+j-1}{j-1}\alpha^n
 =\frac1{(j-1)!}\left(\frac{d}{d\alpha}\right)^{j-1}
     \left[\alpha^{j-1}\frac{\alpha^{m+1}-1}{\alpha-1}\right].
\]
Here $\alpha\ne1$ because $|\alpha|=q^{1/2}>1$.

\begin{cor}\label{corollary: bounded height}
With the notation of
Theorem \ref{theorem: unweighted count}, the following identity holds
for every $B\geq1$:
\begin{align*}
 N(B, \PPP(\vec\lambda)(K))
 ={}\sum_{r\in D_q}\varphi(r)\lead{\vec\lambda^{(r)}}
       \frac{q^{(m+1)\lvert\vec\lambda^{(r)}\rvert}-1}{q^{\lvert\vec\lambda^{(r)}\rvert}-1}
 +\sum_\alpha\sum_{j=1}^{m_\alpha}\beta_{\alpha,j}S_{\alpha,j}(m)
   +\sum_{n=0}^m\epsilon_n.
\end{align*}
For $g>0$, put $M=\max_\alpha m_\alpha$. Then
\begin{equation*}
 N(B, \PPP(\vec\lambda)(K))
 =\sum_{r\in D_q}\varphi(r)\lead{\vec\lambda^{(r)}}
       \frac{q^{(m+1)\lvert\vec\lambda^{(r)}\rvert}-1}{q^{\lvert\vec\lambda^{(r)}\rvert}-1}
  +O_{C,\vec\lambda,q}\bigl((m+1)^{M-1}q^{m/2}\bigr).
\end{equation*}
In every genus, as $m\to\infty$,
\begin{equation*}
 N(q^m, \PPP(\vec\lambda)(K))
 \sim\gcd(\delta,q-1)\lead{\vec\lambda}
       \frac{q^{\lvert\vec\lambda\rvert}}{q^{\lvert\vec\lambda\rvert}-1}q^{m\lvert\vec\lambda\rvert}.
\end{equation*}
\end{cor}
\begin{proof}
Sum Theorem \ref{theorem: unweighted count} for $n = 0, \dots, m$.
Since $|\alpha|=q^{1/2}>1$,
$S_{\alpha,j}(m)=O((m+1)^{j-1}q^{m/2})$. Lastly, only the sectors with
$\vec\lambda^{(r)}=\vec\lambda$ have exponent $\lvert\vec\lambda\rvert$. Summing $\varphi(r)$ over these gives
$\gcd(\delta,q-1)$. All other terms are of smaller order.
\end{proof}

\section{Motivic stabilization}\label{section: motivic stabilization}
Set $\MMM_k=\grotuh[\LL^{-1}]$.
Its dimensional filtration $F^r\MMM_k$ is the additive subgroup generated
by classes $[X]\LL^{-j}$ with $\dim X-j\leq-r$.
Let
\[
 \hatgrotuh=\varprojlim_r\MMM_k/F^r\MMM_k.
\]
Write $\vdim(x)\leq d$ to mean $x\in F^{-d}$.
The map $\MMM_k\to\hatgrotuh$ extends to $\Grotuh$ since
\(
 (\LL^j-1)^{-1}=\sum_{v\geq1}\LL^{-jv}
\)
converges in $\hatgrotuh$ for every $j\geq1$.

Put $b_0=1$. Define $b_e$ for $e \geq 1$ by
\begin{equation*}
 b_e=-\sum_{j=1}^e[\Sym^j C]b_{e-j}.
\end{equation*}
Then $\sum_{e\geq0}b_et^e=\mot(t)^{-1}$.

\begin{lem}\label{lemma: Z(L^-|lambda|) converges}
For any integer $s>1$, the series
\[
 \mot(\LL^{-s}) = \sum_{e=0}^\infty[\Sym^e C]\LL^{-se},
\]
converges in $\hatgrotuh$ with inverse
\[
 \mot(\LL^{-s})^{-1} = \sum_{e = 0}^\infty b_e \LL^{-se}.
\]
\end{lem}
\begin{proof}
By induction on the definition, $\vdim(b_e)\leq e$
since $\dim\Sym^j C=j$. As each term in both series and their product is in $F^{(s-1)e}$, their tails tend to zero, so they converge
in $\hatgrotuh$.
\end{proof}

Let $d_n=n\lvert\vec\lambda\rvert+N(1-g)$. By Proposition \ref{proposition: riemann-roch threshold}, $\dim \WW_n = d_n$ for $n \geq c_0$.
\begin{lem}\label{lemma: motivic stabilization for W_n}
We have
\begin{equation*}
 A_\infty \coloneqq \lim_{n\to\infty}\LL^{-d_n}\{\WW_n\}
 =\frac{[\Jac C]\LL^{-g}}{1-\LL^{-1}}.
\end{equation*}
Moreover, there is a constant $M_0$ such that
$\vdim(\LL^{-d_n}\{\WW_n\})\leq M_0$ for every $n\geq0$.
\end{lem}
\begin{proof}
For $n\geq c_0$, Proposition \ref{proposition: riemann-roch threshold} gives
\[
 \LL^{-d_n}\{\WW_n\}
 =\frac{[\Jac C]\LL^{-g}}{1-\LL^{-1}}
  -\frac{[\Jac C]\LL^{-d_n}}{\LL-1}.
\]
The second term has virtual dimension at most $g-d_n-1$ and tends
to zero.
The virtual dimension of the stable terms is uniformly bounded. We can increase it to include the finitely many indices $n<c_0$ to get $M_0$.
\end{proof}

Now, we can compute the stable limit of the height moduli.
\begin{thm}\label{theorem: motivic stabilizationf W_n^min}
We have
\begin{equation*}
 \lim_{n\to\infty}\LL^{-d_n}\{\WWW[n]\}
 =\frac{[\Jac C]\LL^{-g}}{1-\LL^{-1}}\mot(\LL^{-\lvert\vec\lambda\rvert})^{-1}.
\end{equation*}
Equivalently,
\begin{equation*}
 \lim_{n\to\infty}\LL^{-n\lvert\vec\lambda\rvert}\{\WWW[n]\}
 =\frac{[\Jac C]\LL^{(N+1)(1-g)}}{(\LL-1)\mot(\LL^{-\lvert\vec\lambda\rvert})}.
\end{equation*}
\end{thm}
\begin{proof}
Invert the convolution in Corollary \ref{corollary: W is a convolution of W^min and Sym} coefficientwise:
\[
 \{\WWW[n]\}=\sum_{e=0}^nb_e\{\WW_{n-e}\}.
\]
Put $A_m=\LL^{-d_m}\{\WW_m\}$.
Since $d_n-d_{n-e}=e\lvert\vec\lambda\rvert$ for all $e\leq n$, we obtain
\begin{equation*}
 \LL^{-d_n}\{\WWW[n]\}
 =\sum_{e=0}^n A_{n-e}b_e\LL^{-e\lvert\vec\lambda\rvert}.
\end{equation*}
The uniform bound from Lemma \ref{lemma: motivic stabilization for W_n}
gives
\begin{equation*}
 \vdim(A_{n-e}b_e\LL^{-e\lvert\vec\lambda\rvert})\leq M_0-(\lvert\vec\lambda\rvert-1)e.
\end{equation*}
Thus, for every $E$, the tail $e>E$ belongs to
$F^{(\lvert\vec\lambda\rvert-1)(E+1)-M_0}$, independently of $n$.
Fixing the first $E$ terms, let $n\to\infty$ and replace
$A_{n-e}$ by $A_\infty$. Then let $E\to\infty$. By Lemma \ref{lemma: Z(L^-|lambda|) converges}, this gives $A_\infty\mot(\LL^{-\lvert\vec\lambda\rvert})^{-1}$ and proves the first claim. Multiplication by $\LL^{N(1-g)}$ finishes the proof.
\end{proof}

\section{Examples}\label{section: examples}
\subsection{Genus zero}\label{section: genus zero}
Let $C=\PP^1$. Then $J=\Spec k$, $c_0=0$, and $\kapnum=1$.
Theorem \ref{thm:fac-of-mot-ht-zeta} becomes
\begin{equation*}
 Z_{\vec\lambda,\PP^1}(t)
 =\frac{1-\LL t}{1-\LL^{\lvert\vec\lambda\rvert} t}
   \left([\PP^N]+\frac{\LL^{\lvert\vec\lambda\rvert}-\LL^{N+1}}{\LL-1}t\right).
\end{equation*}
When $\vec\lambda=(1,\ldots,1)$, the coefficient of $t$ in parentheses is zero, and $\LL^{N+1}[\PP^{\lvert\vec\lambda\rvert-N-2}]$ otherwise.
This agrees with the weighted formula of
\cite[Theorem 8.9]{bps}. Applying it to the rational sectors, and retaining
the nonsplit components as in Theorem \ref{thm:fac-of-inertia}, recovers
the inertia formula of \cite[Lemma 8.8 and Theorem 8.9]{bps} in $\Grotuh$. Their genus-zero calculation is stated in $\Groth$.

For a single weight $d\geq2$, the target is $\B\mu_d$ and
\[
 Z_{(d),\PP^1}(t)
 =\frac{(1-\LL t)(1+\LL[\PP^{d-2}]t)}{1-\LL^d t}.
\]
The height-0 moduli is $\WWW[0] = \B\mu_d$ with $\{\WWW[0]\}=1$ for every $d$. Over $\FF_q$,
\[ \III Z_{(d), \PP^1}(t) = [\mu_d] Z_{(d), \PP^1}(t) \]
with $\#_q [\mu_d] = \gcd(d, q-1)$.

\subsection{Ordinary projective space}
Let $\vec\lambda=(1,\ldots,1)$. Then $\PPP(\vec\lambda) = \PP^N$.
Minimality corresponds to base-point freeness. Therefore $\WWW[n]\simeq\Hom_n(C,\PP^N)$,
where degree is measured by $\OO_{\PP^N}(1)$.
There are no nontrivial automorphisms, so
$N_n^\wt(1,\ldots,1) = N_n(1,\ldots,1)$ for every $n \geq 0$.

For $k=\FF_q$ and $g>0$, Theorem \ref{theorem: weighted count} yields
\[
 |\Hom_n(C,\PP^N)(\FF_q)|
 =\frac{h q^{(N+1)(1-g)}}{(q-1)\zeta_C(N+1)}q^{(N+1)n}
   +O_{C,N,q}\bigl((n+1)^{M-1}q^{n/2}\bigr).
\]
The exact Frobenius and small-height terms are given there. This recovers the arithmetic structure of
DiPippo--Wan \cite{dipippo,wan}; the new statement here is its motivic
origin.

For $C=\PP^1$,
\[
 Z_{(1,\ldots,1),\PP^1}(t)
 =[\PP^N]\frac{1-\LL t}{1-\LL^{N+1}t}.
\]
Extracting coefficients and summing the finite geometric progression gives
an exact formula, for every integer $m\geq0$,
\begin{equation*}
 \#\{x\in\PP^N(\FF_q(t)) \colon H(x)\leq q^m\}
 =1+(q+q^2+\cdots+q^N)q^{(N+1)m}.
\end{equation*}

\subsection{The weighted projective line \texorpdfstring{$\PPP(4,6)$}{P(4,6)}}
Assume $\ch k\ne2,3$. The nonempty fixed-coordinate tuples for
$\vec\lambda=(4,6)$ are
\[
 \begin{array}{c|c|c}
 \text{order }r&\vec\lambda^{(r)}&\lvert\vec\lambda^{(r)}\rvert\\\hline
 1,2&(4,6)&10\\
 3,6&(6)&6\\
 4&(4)&4.
 \end{array}
\]
If all twelfth roots of unity lie in $k$, Theorem \ref{thm:fac-of-inertia}
gives
\[
 \III Z_{(4,6),C}=2Z_{(4,6),C}+4Z_{(6),C}+2Z_{(4),C}.
\]
Over $\FF_q$, without a splitting hypothesis, the exact identity is
\begin{equation*}
 N_n(4,6)=2N_n^\wt(4,6)
   +4\mathbf1_{6\mid q-1}N_n^\wt(6)
   +2\mathbf1_{4\mid q-1}N_n^\wt(4).
\end{equation*}
The exponential part of $N_n(4, 6)$ is given by
\[
 2\lead{(4,6)}q^{10n}
 +4\mathbf1_{6\mid q-1}\lead{(6)}q^{6n}
 +2\mathbf1_{4\mid q-1}\lead{(4)}q^{4n}.
\]

\subsection{A genus-one base}
Let $C=E$ be an elliptic curve with origin $x_0$. Consider $\vec\lambda = (2,3)$ in characteristic different from $2$ and $3$.
Proposition \ref{proposition:degree-zero} gives
\[
 \{\WW_0\}=[E[2]]+[E[3]]+\LL-1.
\]
Over an algebraically closed field this is $\LL+12$.
Remark \ref{remark: elliptic Q} gives the completely explicit numerator
\[
 Q_{(2,3),E}(t)
 =\{\WW_0\}(1-t)(1-\LL^5t)+[E][\PP^4]t.
\]
The resulting zeta function is
\begin{equation*}
 Z_{(2,3),E}(t)
 =\frac{(1-\LL t)
       \bigl(\{\WW_0\}(1-t)(1-\LL^5t)+[E][\PP^4]t\bigr)}
       {\bigl(1+([E]-1-\LL)t+\LL t^2\bigr)(1-\LL^5t)}.
\end{equation*}

Over $\FF_q$, put $h=|E(\FF_q)|$. Then
\[
 \sum_{n = 0}^\infty N_n^\wt(2, 3) t^n = \frac{(1 - qt)((|E[2](\FF_q)|+|E[3](\FF_q)|+q-1)(1 - t)(1 - q^5 t) + h (1 + \dots + q^4) t)}{(1 - (q+ 1 - h)t + qt^2)(1 - q^5 t)}.
\]
If $P_E(t)=(1-\alpha t)(1-\beta t)$ with $\alpha\ne\beta$, the
nonleading terms for $n\geq1$ are
$B_\alpha\alpha^n+B_\beta\beta^n$. If $\alpha=\beta$, the corresponding
term has the form $(B_1+B_2(n+1))\alpha^n$.
Both cases are allowed by Theorem \ref{theorem: weighted count}.

Finally,
\[
 N_n(2,3)=N_n^\wt(2,3)+N_n^\wt(2)
              +2\mathbf1_{3\mid q-1}N_n^\wt(3).
\]
Thus the possible exponential powers are $q^{5n}$, $q^{2n}$, and
$q^{3n}$, while the source curve contributes the $q^{n/2}$-scale
oscillation.

\printbibliography
\end{document}